\documentclass[preprint, 11pt]{elsarticle}

\usepackage{amssymb}
\usepackage{amsthm}
\usepackage{lineno}
\usepackage{amsmath}
\usepackage[latin1]{inputenc}
\usepackage{enumerate}
\usepackage{xcolor}
\usepackage{graphicx}
\usepackage{float}
\usepackage{epstopdf}
\usepackage{caption}
\usepackage{subcaption}
\usepackage{fancyhdr}
\usepackage{mathtools}
\usepackage{bm}
\usepackage[expansion=false]{microtype}

\usepackage{geometry}
\usepackage[figuresright]{rotating}

\usepackage[colorlinks=true,linkcolor=blue,citecolor=blue,urlcolor=blue]{hyperref}

\numberwithin{equation}{section}

\newtheorem{theorem}{Theorem}[section]
\newtheorem{proposition}[theorem]{Proposition}
\newtheorem{lemma}[theorem]{Lemma}

\newtheorem{remark}[theorem]{Remark}

\newcommand{\E}{\mathcal{E}}

\newcommand{\norm}[1]{\left\lVert #1\right\rVert}

\newcommand{\Hrad}{H_r^1(0,R)}

\makeatletter
\def\ps@pprintTitle{%
     \let\@oddhead\@empty
     \let\@evenhead\@empty
     \let\@evenfoot\@oddfoot}
\makeatother

\begin{document}

\begin{frontmatter}

\title{Finite-time blow-up criterion for the fully parabolic Keller-Segel system in higher dimension}


\author[label1]{Ke Lin}
\ead{linke@swufe.edu.cn}

\author[label1]{Wenjie Zhang \corref{cor1}}
\ead{wenjoyz@163.com}

\address[label1]{School of Mathematics, Southwestern University of Finance and Economics, Chengdu, 610074, P.R. China.}

\cortext[cor1]{Corresponding author.}

\begin{abstract}
\indent In this paper, we establish a finite-time blow-up criterion for the fully parabolic Keller-Segel system in a ball $B_R(0)\subset\mathbb R^N$ with $N\geq 3$. It is shown that the corresponding positive radial solution blows up in finite time if its initial energy is strictly below the infimum of the energies of all positive radial stationary solutions with the same mass. To control possible singularities of stationary solutions near the origin, we derive suitable singularity estimates directly from the stationary equations, without imposing any additional regularity or growth assumptions. These estimates allow us to remove the additional growth restriction imposed in [N. Mizoguchi, \textit{SIAM J. Math. Anal.}, 52 (2020), pp. 5840-5864] and extend the stationary-energy blow-up criterion from $N=3,4$ to all dimensions $N\geq 3$.

\end{abstract}

\begin{keyword}
Chemotaxis \sep  Blow-up \sep Energy method

\textit{2020 MSC: }  92C17 \sep 35B44  \sep  35K55 \sep  35K20
\end{keyword}

\end{frontmatter}

\section{Introduction}

In the present paper, we consider the following fully parabolic Keller-Segel system
\begin{equation}\label{1.1}
\begin{cases}
u_t=\Delta u-\nabla \cdot(u\nabla v), & x\in\Omega,\ t>0,\\
v_t=\Delta v-v+u, & x\in\Omega,\ t>0,\\
\partial_\nu u=\partial_\nu v=0, & x\in\partial\Omega,\ t>0,\\
u(x,0)=u_0(x),\quad v(x,0)=v_0(x), & x\in\Omega,
\end{cases}
\end{equation}
where $\Omega=B_R(0)\subset\mathbb R^N$ $(N\ge3)$, and $\nu$ is the outward unit normal vector on $\partial\Omega$. The Keller-Segel model \eqref{1.1}, originally proposed in  \cite{KellerSegel1970}, provides a fundamental framework for describing chemotactic aggregation in the cellular slime mold \textit{Dictyostelium discoideum}. Here, $u=u(x,t)$ and $v=v(x,t)$ denote the cell density and the concentration of the chemoattractant produced by the cells, respectively. The diffusion terms $\Delta u$  and $\Delta v$ capture the dispersal of cells and chemoattractant, respectively, whereas the chemotactic term $-\nabla \cdot(u\nabla v)$ depicts the directed movement of cells toward regions of higher chemoattractant concentration. The competition between diffusion and chemotactic attraction may lead to the formation of highly concentrated cell aggregates, which can eventually develop into singularities \cite{HillenPainter2009,Horstmann2003}. From a mathematical point of view, this phenomenon can be characterized as blow-up of the solution at time $t=T$, that is,
$$
\limsup_{t\nearrow T}\|u(\cdot,t)\|_{L^\infty(\Omega)}=\infty.
$$

The analysis of blow-up in fully parabolic Keller-Segel system is difficult due to the dynamic coupling between the cell density and the chemoattractant. In addition, since chemoattractant density reaches its equilibrium on a shorter time scale than the cells, a simplified parabolic-elliptic system
\begin{equation}\label{1.101}
\begin{cases}
u_t=\Delta u-\nabla\cdot(u\nabla v), & x\in\Omega,\ t>0,\\
0=\Delta v-\mu+u,\quad\mu:=\frac{1}{|\Omega|}\int_{\Omega}u,  & x\in\Omega,\ t>0,\\
\partial_\nu u=\partial_\nu v=0, & x\in\partial\Omega,\ t>0,\\
u(x,0)=u_0(x), & x\in\Omega,
\end{cases}
\end{equation}
has been investigated \cite{JL1992}. The component $v$ can be expressed in terms of $u$ via the second equation, and consequently we reduce the system to a nonlocal equation for $u$.  Owing to this elliptic structure, the second-moment method works well for the simplified single equation, making the parabolic-elliptic system \eqref{1.101} more amenable to analysis than the fully parabolic system \eqref{1.1}, particularly with regard to the blow-up phenomenon. In two dimensions, many results reveal that the behavior of solution strongly relies on the total mass
$$
m=\int_{\Omega}u_0d x.
$$ Specifically, the solution of \eqref{1.101} exists globally in time whenever $m<m_c:=4\pi$ ($m_c:=8\pi$ when $\Omega$ is a disk), whereas when $m>m_c$, a finite-time blow-up solution exists \cite{BN1994,JL1992,NT1995,NT2001,NS1998}. The global results for the critical mass $m=m_c$ can be found in \cite{BKLN200601,BKLN200602,KS2009,MLL2026}. In three or higher dimensions, finite-time blow-up on a ball may occur for arbitrarily small positive mass \cite{NT1995,SM2019}. Moreover, it is proved in \cite{Winkler2019} that this problem exhibits a novel type of critical mass phenomenon in the ball $\Omega=B_R(0) \subset\mathbb{R}^N$ with $N\geq 2$. More precisely, there exists a number $m_{\text{all}}(N,R)>0$ such that every nonconstant radially symmetric initial data more concentrated than the homogeneous equilibrium leads to finite-time blow-up whenever $m>m_{\mathrm{all}}(N,R)$. In contrast, if $m<m_{\mathrm{all}}(N,R)$, there exist more concentrated initial data that generate global bounded solutions. A related critical mass phenomenon was further investigated in \cite{FLW2022} under a different boundary condition, revealing the existence of two distinct critical masses (see also \cite{WW2026}).

For the fully parabolic system \eqref{1.1}, blow-up for \eqref{1.1} also occurs in higher dimensions, although it has been shown that no blow-up occurs in one dimension \cite{OY2001}. In two dimensions, for subcritical mass $m<m_c$, the solution is globally bounded \cite{MW2018,NSY1997}. However, critical or supercritical mass permits blow-up, possibly in finite or infinite time \cite{HV1997,HW2001,M2013,M2020,M202002}. In three or higher dimensions,  unbounded solutions were constructed in \cite{Winkler2010}, and finite-time blow-up radial solutions exist for every positive mass \cite{Winkler2013}. However, for any mass $m>0$, the spatially homogeneous positive steady state $(u,v)\equiv \left(\frac{m}{|\Omega|},\frac{m}{|\Omega|}\right)$  gives a global bounded solution, while initial data arbitrarily close to this  steady state in an appropriate topology can lead to finite-time blow-up \cite{J2020,Winkler2013}. Thus, when $N\ge3$, the amount of mass alone may be insufficient to determine whether finite-time blow-up occurs. Compared with the work in \cite{FLW2022,Winkler2019} on the parabolic-elliptic type, it is therefore natural to ask, for a given initial mass,  what condition will induce the solution of \eqref{1.1} blows up finite-time?

To address this question, the following radial Lyapunov functional
\begin{equation}\label{1.2}
\begin{split}
\E[u(t),v(t)] = \int_0^R \left(u\log u+\frac12 v_r^2+\frac12v^2-uv \right)r^{N-1} d r,
\end{split}
\end{equation}
plays a key role, which measures the competition between diffusion and chemotactic attraction, where $r=|x|$ and $0\log0=0$ by convention. For positive radial solutions, it satisfies the energy-dissipation identity
\begin{equation}\label{1.3}
\begin{split}
\frac{d }{d t}\E [u(t),v(t)]= -\mathcal{D}(t),
\end{split}
\end{equation}
where
\begin{equation*}
\begin{split}
\mathcal{D}(t) :=\int_0^R |f(r,t)|^2 r^{N-1}d r +\int_0^R |g(r,t)|^2 r^{N-1}d r
\end{split}
\end{equation*}
with
\begin{equation*}
\begin{split}
f:=-v_t  \quad\text{and}\quad g:=\frac{u_r}{\sqrt u}-\sqrt u v_r.
\end{split}
\end{equation*}
Based on this structure, a blow-up criterion was derived through a comparison between the initial energy of $\E$ and the energy of stationary solutions with given mass. This approach provides an energy threshold determined by the stationary structure of the system, rather than by auxiliary a priori estimates in \cite{Winkler2013}. Such a criterion was first established in two dimensions \cite{MW2018}, and subsequently extended to dimensions $N=2,3,4$ \cite{M2020}. The associated radial stationary system reads
\begin{equation}\label{1.4}
\begin{split}
\begin{cases}
u_r - u v_r = 0, & \text{in } (0, R), \\
\dfrac{[r^{N-1} v_r]_r}{r^{N-1}} - v + u = 0, & \text{in } (0, R), \\[10pt]
u_r(R) = v_r(R) = 0.
\end{cases}
\end{split}
\end{equation}
For $N=3,4$, the stationary solutions considered in \cite{M2020} may exhibit a singularity at the origin. The following growth condition was imposed on the stationary solution $(u_s,v_s)$
\begin{equation}\label{1.5}
\limsup_{r\rightarrow 0} r^2u_s(r) < +\infty
\end{equation}
in order to control such singular stationary solutions and to obtain the energy estimates. This condition is motivated by the convergence argument in the Lyapunov method. Indeed, although dissipation, together with suitable estimates, ensures convergence of global radial solutions along suitable time sequences to a stationary state locally, the limiting state may be singular at $r=0$. Therefore, it is necessary to control this singularity to make the energy $\mathcal{E}[u_s,v_s]$ well defined and to complete the comparison of stationary energy.

\indent\textbf{Main idea and results}. To remove the growth condition on the stationary solution $(u_s,v_s)$, we derive suitable pointwise estimates directly from the stationary equations and the finite-mass condition (see Lemma \ref{l4.1}). These estimates ensure the required integrability of the stationary energy and allow us to establish a lower bound for the stationary energy (see Lemma \ref{l5.1}). If a radial smooth solution exists globally for all time, the energy-dissipation estimate in \cite{Winkler2013} provides a lower bound for its energy, which together with \eqref{1.3} yields
\begin{equation*}
		\int_0^\infty \mathcal{D}(t)dt=	\int_0^\infty\int_0^R\left(|f(r,t)|^2+|g(r,t)|^2\right)r^{N-1}drdt<\infty.
\end{equation*}
Consequently, there exists a time sequence $\{t_n\}_{n\in\mathbb{N}}$ such that  $\mathcal{D}(t_n)\to 0$ as $n\rightarrow\infty$. With the help of the radial $N$-th moment identity (see Lemma \ref{lemma for equalitity for rNu}), we establish uniform estimates for the solution along time sequence $\{t_n\}_{n\in\mathbb{N}}$ near the origin and employ compactness arguments to extract a limiting stationary solution with the same mass as the initial data (see Lemma \ref{l3.3}). This allows us to compare the initial energy with the energy of stationary solutions and establish a blow-up criterion.

To formulate it, we introduce the initial-data class and some radial notation. Let
\begin{equation}\label{1.6}
\mathcal{ID}:=
\left\{(u_0,v_0)\in C^0(\overline\Omega)\times W^{1,\infty}(\Omega): u_0,v_0 \text{ are radial and strictly positive on } \overline\Omega\right\}.
\end{equation}
For $1\le p<\infty$, we use the weighted spaces
\begin{equation*}
\begin{split}
L_r^p(0,R):=L^p\bigl((0,R);r^{N-1} d r\bigr)\quad\text{and} \quad\Hrad:=\left\{h:h\in L_r^2(0,R),h_r\in L_r^2(0,R)\right\}.
\end{split}
\end{equation*}
These spaces are endowed with the following norms:
\begin{equation*}
\begin{split}
\norm{\phi}_{L_r^p(0,R)}
:=
\left(\int_0^R |\phi|^p r^{N-1} d r\right)^{\frac{1}{p}},
\qquad
\norm{\phi}_{\Hrad}
:=
\left(\int_0^R
\bigl[(\phi_r(r))^2+\phi^2(r)\bigr]r^{N-1} d r\right)^{\frac{1}{2}}.
\end{split}
\end{equation*}
Let $M>0$ denote the radial mass, we define
\begin{equation*}
\begin{split}
\mathcal{S}_{M,N}:=\Big\{
&(u_s,v_s)\,\big|\,(u_s,v_s) \text{ is a radial regular stationary solution of \eqref{1.1}} \text{ with }\\
&\qquad\qquad \norm{u_s}_{L_r^1(0,R)} = M \text{ such that } u_s(r)>0 \text{ and } v_s(r)>0 \text{ in } (0,R]\Big\}
\end{split}
\end{equation*}
and
\begin{equation*}
\begin{split}
\widetilde{\mathcal{E}}_{*,N}(M):=\inf\left\{\mathcal{E}[u_s,v_s]\,\big|\,(u_s,v_s)\in\mathcal{S}_{M,N} \right\}.
\end{split}
\end{equation*}
Note that $\widetilde{\mathcal{E}}_{*,N}(M)>-\infty$. We now in a position to state our main result.
\begin{theorem}\label{t1.1}
Let $N\ge3$, $R>0$ and $M>0$.  Suppose that $(u_0,v_0) \in \mathcal{ID}$ with  $\norm{u_0}_{L_r^1(0,R)} = M $. If
\begin{equation}\label{1.7}
\begin{split}
\E[u_0,v_0]< \widetilde{\mathcal E}_{*,N}(M),
\end{split}
\end{equation}
then the solution of \eqref{1.1} blows up in finite time.
\end{theorem}

\begin{remark}
Compared with \cite{M2020}, Theorem \ref{t1.1}  extends the stationary-energy blow-up criterion from $N=3,4$ to any $N\ge3$. Furthermore, no additional growth restriction \eqref{1.5} is needed in the definition of $\mathcal{S}_{M,N}$.
\end{remark}

The organization of this paper is as follows. Section \ref{s2} provides the extensibility criterion of the local smooth solution and $N$-th moment identity. In Section \ref{s3},  we suppose for contradiction that the radial solution of \eqref{1.1} is global in time, which allows us to establish the stationary limit with given mass. Section \ref{s4} analyzes the behavior of stationary solutions near the origin and establishes a lower bound for their energy. This bound is then used to prove Theorem \ref{t1.1} by contradiction.


\section{Preliminaries}\label{s2}
We begin by recalling the local solvability, extensibility criterion, and mass inequalities for positive radial solution of the system \eqref{1.1} (see \cite[Lemma 2.1]{Winkler2013} for example).
\begin{lemma}\label{l2.1}
Let $\Omega=B_R(0)\subset \mathbb{R}^N$ with $N\ge3$, $q\in(N,\infty)$, and let $(u_0,v_0)\in\mathcal{ID}$. There exist $T_{\max}\in(0,\infty]$ and a uniquely determined couple $(u,v)$ of radially symmetric functions satisfying the inclusions
\begin{equation}\label{2.1}
\begin{split}
\begin{cases}
u\in C^0\big([0,T_{\max});C^0(\overline\Omega)\big) \cap C^{2,1}\big(\overline\Omega\times(0,T_{\max})\big),\\
v\in C^0\big([0,T_{\max});W^{1,q}(\Omega)\big) \cap C^{2,1}\big(\overline\Omega\times(0,T_{\max})\big),
\end{cases}
\end{split}
\end{equation}
which solves \eqref{1.1} classically in $\Omega\times(0,T_{\max})$ and has the   property
\begin{equation}\label{2.2}
\begin{split}
\text{either } T_{\max} =\infty,\quad \text{ or }\quad \|u(\cdot,t)\|_{L^\infty(\Omega)}\rightarrow\infty \quad \text{as } t\nearrow T_{\max}.
\end{split}
\end{equation}
In addition, the solution fulfills
\begin{equation}\label{2.3}
\begin{split}
\int_0^R u(r,t)r^{N-1}d r=\int_0^R u_0(r)r^{N-1}d r=M
\end{split}
\end{equation}
and
\begin{equation}\label{2.4}
\begin{split}
\int_0^R v(r,t)r^{N-1}d r\le K_0:= \max\left\{M,\int_0^R v_0(r)r^{N-1}d r\right\}
\end{split}
\end{equation}
for all $t\in(0,T_{\max})$, and the energy equality \eqref{1.3} holds.
\end{lemma}

Let $(u,v)$ be a smooth positive radial solution of \eqref{1.1} on $(0,T_{\max})$, where $T_{\max}>0$ is the maximal existence time of solution. Throughout the sequel, for convenience we write $u(r,t)$ and $v(r,t)$ as $u(r)$ and $v(r)$ when no confusion arises, and use $f'$ to denote $f_r$ for any smooth function $f=f(r)$ on $(0,R]$ without further comment. We  assume that $N\geq 3$, and that the radius $R>0$ of the ball $\Omega$ be fixed.

Next, we show $N$-th moment identity for the radial solution of \eqref{1.1}. This identity has been used in \cite[Lemma 3.4]{M2020} to prove the finite-time blow-up criterion for \eqref{1.1} in dimension two.

\begin{lemma}\label{lemma for equalitity for rNu} Let $(u,v)$ be a radial solution of (\ref{1.1}) on $(0,T_{\max})$ with  $(u_0,v_0)\in \mathcal{ID}$. For any $t\in(0,T_{\max})$ and $r\in (0, R]$, the following identity holds:
	\begin{equation}\label{indentity for rNu}
		\begin{split}
			\frac{N-2}{2}A(r)+\frac{N}{2}B(r) =& NU(r)-r^Nu(r) +\frac{r^N}{2}\bigl(v^2(r)- (v'(r))^2 \bigr)\\
			&+ \int_0^r\sqrt{u(\rho)}g(\rho)\rho^N d\rho - \int_0^rf(\rho)  v'(\rho) \rho^N d\rho,
		\end{split}
	\end{equation}
where
\begin{equation*}
	\begin{split}
		U(r):=\int_0^r u(\rho)\rho^{N-1} d\rho,\quad A(r):=\int_0^r (v'(\rho))^2\rho^{N-1} d\rho, \quad B(r):=\int_0^r v^2(\rho)\rho^{N-1}d\rho.
	\end{split}
\end{equation*}
	Moreover,
	\begin{equation}\label{inequality for integral for ug}
			\left|\int_0^r\sqrt{u(\rho)}g(\rho)\rho^Nd\rho \right| \le r\sqrt{U(r)} \norm g_{L_r^2(0,R)}
	\end{equation}
	and
	\begin{equation}\label{inequality for integral for fv'}
			\left|\int_0^r f(\rho)  v'(\rho)   \rho^Nd\rho \right| \le r\sqrt{A(r)}\norm f_{L_r^2(0,R)}.
	\end{equation}
\end{lemma}
\begin{proof}
	As $f=-v_t$, we write $\eqref{1.1}_2$ in polar coordinates to see that
	\begin{equation*}
			-v''-\frac{N-1}{r}v'+v=u+f,
	\end{equation*}
where multiplying it by $r^Nv'$ and integrating over $(0,r)$ yields
	\begin{equation*}
				\begin{split}
	-\frac{1}{2}\int^r_0\left((v'(\rho))^2\right)'\rho^Nd\rho -&(N-1)\int^{r}_0 (v' (\rho))^2\rho^{N-1}d\rho+\int^r_0v'(\rho)v(\rho)\rho^Nd\rho\\
	=&\int^r_0u(\rho)v'(\rho)\rho^N d\rho+\int^r_0f(\rho)v'(\rho)\rho^N d\rho.
		\end{split}	
\end{equation*}
Now we deal with the terms in above identity. First, integrating by parts yields
	\begin{equation*}
			-\frac{1}{2}\int^r_0\left((v'(\rho))^2\right)'\rho^Nd\rho -(N-1)\int^{r}_0 (v'(\rho))^2\rho^{N-1}d\rho=-\frac{r^N}{ 2} v'(r)^2-\frac{N-2}{2}A(r)
	\end{equation*}
	and
	\begin{equation*}
		\begin{split}
			\int_0^r v'(\rho)v(\rho)\rho^N d\rho = \frac{r^N }{2}v^2(r)-\frac N2B(r).
		\end{split}
	\end{equation*}
Then from the definition of $g$, we obtain
	\begin{equation*}
		\begin{split}
			\int_0^r u(\rho)  v'(\rho)  \rho^N d\rho
			&=\int_0^r  u'(\rho)  \rho^N d\rho -\int_0^r\sqrt{u(\rho)} g(\rho) \rho^N d\rho\\
			&= r^Nu(r)-NU(r) -\int_0^r\sqrt{u(\rho)} g(\rho)\rho^Nd\rho.
		\end{split}
	\end{equation*}
	Collecting above identities gives \eqref{indentity for rNu}.
	
Applying the Cauchy-Schwarz inequality, we get
	\begin{equation*}
		\begin{split}
			\left| \int_0^r\rho^N\sqrt u g d\rho \right|
			&\le \left( \int_0^r u(\rho)\rho^{N+1} d\rho \right)^{\frac{1}{2}} \left( \int_0^r g^2(\rho)\rho^{N-1} d\rho \right)^\frac{1}{2}\\ &\le r\sqrt{U(r)} \norm g_{L_r^2(0,R)}
		\end{split}
	\end{equation*}
and
	\begin{equation*}
		\begin{split}
			\left|\int_0^r\rho^Nf(\rho)   v'(\rho)  d\rho \right| \le r \sqrt{A(r)} \norm f_{L_r^2(0,R)}.
		\end{split}
	\end{equation*}
	This completes the proof.
\end{proof}

Finally, based on Lemma \ref{lemma for equalitity for rNu}, we claim that the norm $\|v\|_{H^1_r}$ can be controlled by the sum of $\|g\|_{L_r^2}$ and $\|f\|_{L_r^2}$.
\begin{lemma}\label{lemma for bound for v in H12}
	Let $(u,v)$ be a radial  solution of (\ref{1.1}) on $(0,T_{\max})$ with $(u_0,v_0)\in \mathcal{ID}$. There is a constant $C=C(M,K_0,R)>0$ such that
	\begin{equation}\label{inequality for v in H12}
			\norm{v(\cdot,t)}_{H^1_r(0,R)}^2 \le C\left( 1+ \norm{g(\cdot,t)}_{L_r^2(0,R)} + \norm{f(\cdot,t)}_{L_r^2(0,R)}^2 \right)\quad \text{for}\,\,t\in(0,T_{\max}).
	\end{equation}
\end{lemma}
\begin{proof}
In view of \eqref{2.4}, we fix a number $\delta\in\left(0,R/2\right)$ such that $\int_{R-\delta}^Rv(r)r^{N-1}dr\le K_0$. Then there exists a constant $a\in(R-\delta,R)$ such that
	\begin{equation*}
			v(a) \le \frac{2^{N-1}K_0}{ R^{N-1}}\delta^{-1}.
	\end{equation*}
Using the mean value formula twice, H\"{o}lder's inequality and the fact that $a>R/2$, we deduce from that
	\begin{equation*}
				\begin{split}
			|v(R)-v(a)|^2\leq&\left( \int_a^R (v'(\rho))^2 \rho^{N-1}d\rho \right)\left( \int_a^R\rho^{1-N}d\rho \right) \\
			\leq& a^{1-N}\delta A(R)\leq \left(\frac{2}{R}\right)^{N-1}\delta A(R)
					\end{split}
	\end{equation*}
Consequently, there exists a constant $C=C(M,K_0,R)>0$ such that
	\begin{equation}\label{inequality for v2}
			v^2(R) \le C\left(\delta^{-2}+\delta A(R)\right).
	\end{equation}
Based on \eqref{indentity for rNu} and $U(R)=M$, we apply \eqref{inequality for integral for ug}, \eqref{inequality for integral for fv'} and \eqref{inequality for v2} to see that
	\begin{equation*}
		\begin{split}
			\frac{N-2}{2}A(R)+\frac N2B(R)
			\leq& NM+\frac{R^N}{2}v^2(R)+R\sqrt M\norm{g}_{L_r^2(0,R)}+R\sqrt{A(R)}\norm{f}_{L_r^2(0,R)} \\
			\leq& NM+\left(\frac{CR^N}{2}\delta+\frac{N-2}{8}\right)A(R)+R\sqrt M\norm{g}_{L_r^2(0,R)}\\
			&+\frac{2R^2}{N-2}\norm{f}_{L_r^2(0,R)}^2+\frac{CR^N}{2}\delta^{-2}.
		\end{split}
	\end{equation*}
	Taking $\delta\in\left(0,\min\left\{R/2,(N-2)/(4CR^N)\right\}\right)$  proves \eqref{inequality for v in H12}.
\end{proof}

\section{Compactness for global radial solution} \label{s3}
In this senction, we suppose for contradiction that the smooth radial solution of \eqref{1.1} is always global for all time, i.e., $T_{\max}=+\infty$. This assumption will allow us to obtain a uniform lower bound for free energy and to choose a subsequence $t_n\rightarrow\infty$ of time at which the dissipation vanishes.
\begin{lemma}\label{l2.2}
	Let $N\geq 3$, and let $(u, v)$ be a global radial solution of \eqref{1.1} with $(u_0, v_0)\in\mathcal{ID}$. For any $\kappa>N-2$, there exists a constant $C=C(\kappa,M,K_0,\|\nabla v_0\|_{L^2_r(0,R)})>0$ such that
	\begin{equation}
		\label{2.5}
			- C  \le \E [u(t), v(t)] \le \E[u_0, v_0]  \quad\text{for all } t > 0.
	\end{equation}
In particular,
	\begin{equation}\label{2.6}
			\int^{\infty}_0\mathcal{D}(t)dt \le C + \E[u_0, v_0].
	\end{equation}
	In addition, for any $r\in(0,R]$ there exists a sequence $t_n\to\infty$  such that
	\begin{equation}\label{2.7}
			\norm{f(t_n)}_{L_r^2(0,R)}+\norm{g(t_n)}_{L_r^2(0,R)}\rightarrow 0  \quad\text{as } n\to\infty.
	\end{equation}
\end{lemma}
\begin{proof}
	This lemma is given in \cite[Lemmas 3.1 and 3.3]{M2020}. Here we give a short proof for completeness. Assume that $(u,v)$ is a global radial solution of \eqref{1.1}.
	For fixed $\kappa>N-2$,  \cite[Corollary 3.3]{Winkler2013} states that there exists a constant $C_1=C_1(\kappa,M,K_0,\|\nabla v_0\|_{L^2_r(0,R)})>0$ such that
	\begin{equation*}
			v(r,t)\le C_1r^{-\kappa} \quad\text{for } 0<r<R \text{ and }t>0,
	\end{equation*}
Moreover, \cite[Theorem~5.1]{Winkler2013}  allows us to  find $C_2=C_2(\kappa,C_1,M,K_0)>0$ and
	$\theta\in(0,1)$ such that
	\begin{equation*}
			\E[u(t),v(t)]\ge-C_2\left(\mathcal{D}^\theta(t)+1 \right) \quad\text{for all } t>0.
	\end{equation*}

Now we claim that
	\begin{equation}\label{lower bound for E}
		\E[u(t),v(t)]>-2C_2\quad\text{for all}\,\,t>0.
			\end{equation}
Suppose that there exists some $t_0>0$ such that $\E[u(t_0),v(t_0)]\le-2C_2$. Since $\E$ is non-increasing by \eqref{1.3}, $\E[u(t),v(t)]\leq-2C_2$ for $t>t_0$. Then
	\begin{equation*}
			-\frac{d}{d t} \E[u(t),v(t)]=\mathcal{D}(t)\ge\left(\frac{-\E[u(t),v(t)]}{2C_2}\right)^{\frac{1}{\theta}}\quad\text{for}\,\,t>t_0,
	\end{equation*}
which implies that any such solution blows up in finite time, contradicting global classical solvability. Thus we obtain a lower bound for $\E$.

	For every sufficiently large integer $n$, choose $t_n\in[n,n+1]$ such that
	\begin{equation*}
			0\leq\mathcal{D}(t_n)\le 2\int_n^{n+1}\mathcal{D}(t)dt.
	\end{equation*}
Since
\begin{equation*}
	\int_0^\infty \mathcal{D}(t)dt \le\E[u_0,v_0]+2C_2<\infty.
\end{equation*}
by \eqref{lower bound for E}, we deduce that $\mathcal{D}(t_n)\rightarrow 0$ as $n\rightarrow\infty$, which immediately implies \eqref{2.7}. This finishes the proof.
\end{proof}

Now let $\{t_n\}_{n\in\mathbb{N}}$ be the sequence chosen in Lemma \ref{l2.2}. We denote
\begin{equation}\label{definition of un vn and fn}
u_n(\cdot):= u(\cdot, t_n), \quad v_n(\cdot):= v(\cdot, t_n), \quad f_n(\cdot):= f(\cdot, t_n), \quad g_n(\cdot):= g(\cdot, t_n),
\end{equation}
and for $r\in (0,R]$,
\begin{equation*}
\begin{split}
U_n(r):= \int_0^r u_n(\rho)\rho^{N-1}d\rho,\quad A_n(r):=\int_0^r (v_n'(\rho))^2\rho^{N-1}d\rho,
\quad
 B_n(r) :=\int_0^r v^2_n(\rho)\rho^{N-1}d\rho.
\end{split}
\end{equation*}
In the next lemma, we establish uniform estimates for $u_n$ and $v_n$ near the origin, which will be utilized latter.

\begin{lemma}\label{l3.2}
Let $(u,v)$ be a global radial solution of (\ref{1.1}) with $(u_0,v_0)\in\mathcal{ID}$. Let $\{t_n\}_{n\in\mathbb N}$ be the sequence given by Lemma \ref{l2.2}. Then there exists a constant $C=C(M,K_0,R)>0$ such that for any $r\in(0,R]$,
\begin{equation} \label{3.3}
U_n(r)\le C\left( r^{\frac{N-2}{2}}+r^{\frac{N}{2}}\right),
\end{equation}
\begin{equation}\label{3.4}
r^Nv^2_n(r) \le C(r^N+r^2),
\end{equation}
\begin{equation} \label{3.5}
A_n(r)\le C\left( r^{\frac{N-2}{2}}+r^{\frac{N}{2}} +r^N+r^2+r \right),
\end{equation}
\begin{equation} \label{3.6}
B_n(r) \le C(r^N+r^2).
\end{equation}
\end{lemma}
\begin{proof}
Since the dissipation vanishes along the sequence $\{t_n\}_{n\in\mathbb{N}}$, one can find a constant $C_1>0$ such that
\begin{equation*}
\begin{split}
\sup_{n\in\mathbb{N}}\left(\norm{f_n}_{L_r^2(0,R)} +\norm{g_n}_{L_r^2(0,R)} \right)\leq C_1,
\end{split}
\end{equation*}
which together with \eqref{inequality for v in H12} gives
\begin{equation*}
\sup_{n\in\mathbb{N}}\| v_n\|_{H^1_r(0,R)}\leq C_2
\end{equation*}
with $C_2=C_2(M,K_0,R)>0$.

For $r\in\left(0,R/2\right)$, we introduce a radial cut-off function $\eta=\eta(|x|)\in C^{\infty}_c(\mathbb{R}^N)$ satisfying
\begin{equation*}
0\leq \eta\leq 1,\quad	\eta=1 \text{ for }|x|\leq r, \quad \eta=0  \text{ for }|x|\geq 2r \quad \text{and}\quad |\nabla\eta(x)|\leq \frac{C_3}{r}
\quad\text{for all }x\in\mathbb R^N ,
\end{equation*}
where $C_3$ is a positive constant. By the support of $\eta$, we have
\begin{equation*}
		\norm{\eta}_{L_r^2(0,R)} ^2 = \int_0^{2r}\eta^2(\rho)\rho^{N-1}d\rho \le \frac{2^N}{N} r^N
\end{equation*}
and
\begin{equation*}
\norm{\eta'}_{L_r^2(0,R)}^2 \le \frac{C_3^2}{r^{2}}\int_r^{2r}\rho^{N-1}d\rho \le  \frac{ C_3^2  2^N }{N}r^{N-2}.
\end{equation*}
Using $u_n=-v_n'' -\frac{N-1}{r}v_n'+v_n-f_n$ and testing against $\eta r^{N-1}$, we obtain
\begin{equation*}
\begin{split}
\int_0^R u_n(\rho)\eta(\rho)\rho^{N-1}d\rho =
\int_0^R  v_n'(\rho)\eta'(\rho)\rho^{N-1}d\rho
+
\int_0^R\bigl(v_n(\rho)-f_n(\rho)\bigr)
\eta(\rho)\rho^{N-1}d\rho.
\end{split}
\end{equation*}
Since $\text{supp}\,\,\eta\subset B(0,2r)$, using upper bounds for $\norm{\eta'}_{L_r^2(0,R)}$ and $\norm{\eta}_{L_r^2(0,R)}$ shows that
\begin{equation*}
	\begin{split}
U_n(r)\leq& \norm{ v_n'}_{L_r^2(0,R)} \norm{\eta'}_{L_r^2(0,R)}
+\left(\norm{v_n}_{L_r^2(0,R)} +\norm{f_n}_{L_r^2(0,R)}\right)\norm{\eta}_{L_r^2(0,R)}\\
\leq&\frac{C_2C_32^{N-1}}{\sqrt{N}}r^{\frac{N-2}{2}}+(C_1+C_2)\frac{2^{N-1}}{\sqrt{N}}r^{\frac{N}{2}},
\end{split}
\end{equation*}
which proves \eqref{3.3} for $r<R/2$. The estimate for the case $R/2\le r\le R$ follows from the fact $U_n(r)\le M$.

Now we apply \eqref{inequality for v2} and the uniform $H^1_r$-bound for $v_n$ to obtain
\begin{equation*}
\sup_{n} v_n(R)\leq C_4
\end{equation*}
with $C_4=C_4(M,K_0,R)>0$. Consequently, for $0<r<R$, there holds that
\begin{equation*}
\begin{split}
|v_n(r)| &\le |v_n(R)| +
\left( \int_r^R  (v_n'(\rho))^2 \rho^{N-1}d\rho \right)^{\frac{1}{2}} \left( \int_r^R\rho^{1-N}d\rho \right)^{\frac{1}{2}} \\
&\le C_4+C_2\left(\frac{1}{N-2}\right)^{\frac{1}{2}}r^{-\frac{(N-2)}{2}}.
\end{split}
\end{equation*}
This proves  \eqref{3.4}, and  \eqref{3.6} follows from an integration.

To derive \eqref{3.5}, we drop the non-positive terms in \eqref{indentity for rNu} and apply \eqref{inequality for integral for ug}-\eqref{inequality for integral for fv'} and \eqref{3.3}-\eqref{3.4} to see that
\begin{equation*}
\begin{split}
\frac{N-2}{2}A_n(r) +\frac{N}{2}B_n(r)&\le NU_n(r) +\frac{r^N}{2} v_n^2(r)  +r\sqrt{U_n(r)}  \norm{g_n}_{L_r^2(0,R)}\\
&\quad+r \norm{f_n}_{L_r^2(0,R)} \sqrt{A_n(R)}\\
&\le C_{5}\left(U_n(r)+r^Nv^2_n(r)+r\right)\\
&\le C_{5}\left(r^\frac{N-2}{2}+r^\frac{N}{2}+r^N+r^2+r\right),
\end{split}
\end{equation*}
where $C_5=C_5(M,K_0,R)>0$. This completes the proof of \eqref{3.5}.
\end{proof}

In order to obtain the stationary limit from the sequence $(u_n,v_n)$ satisfying $\mathcal{D}(t_n)\to0$ as $n\to \infty$,  we first give a local compactness of the sequence away from the origin. Owing to Lemma \ref{l3.2}, the uniform estimates near the origin enable us to extend the local convergence to strong convergence on $(0,R)$. This produces a finite-mass stationary limit and also rules out loss of mass at the origin.

\begin{lemma}\label{l3.3}
Let $(u,v)$ be a  global radial solution  of (\ref{1.1}) with  $(u_0,v_0)\in \mathcal{ID}$ and $\|u_0\|_{L^1_r(0,R)}=M>0$. Let $\{t_n\}_{n\in\mathbb N}$ be the sequence given
by Lemma \ref{l2.2}. Then after passing to a subsequence, there exist positive functions $u_\infty,v_\infty\in C^2((0,R])$  such that
\begin{equation}\label{3.8}
\begin{split}
\begin{cases}
u_n\rightarrow u_\infty \quad \text{in } C^0_{\mathrm{loc}}((0,R])\cap L_r^1(0,R),\\
v_n\rightarrow v_\infty \quad \text{in } C^1_{\mathrm{loc}}((0,R])\cap \Hrad,
\end{cases}
\end{split}
\end{equation}
Moreover, $(u_\infty,v_\infty)$ satisfies
\begin{equation}\label{3.9}
		\int_0^Ru_\infty r^{N-1}dr=M
\end{equation}
and  solves \eqref{1.4} on $(0,R]$.
\end{lemma}

\begin{proof}
We first infer from Lemma \ref{lemma for bound for v in H12} and \eqref{2.7} that $v_n(\cdot)$ is uniformly bounded in $\Hrad$. In particular, $v_n$ is bounded in $H^1([\varepsilon,R])$ for any fixed $\varepsilon\in(0,R)$. By the compact embedding $H^1([\varepsilon,R])\Subset C^0([\varepsilon,R])$ and a diagonal argument, we may extract a subsequence (still denoted by $\{v_n\}$) and $0\leq v_\infty\in C^0((0,R])$ such that
\begin{equation*}\label{3.10}
v_n\rightarrow v_\infty \quad\text{in } C^0_{\mathrm{loc}}((0,R]).
\end{equation*}

Next, we aim to prove that there exists a function $0\leq u_\infty\in C^0((0,R])$ such that
\begin{equation} \label{convergence for un in C0 local}
		u_n\rightarrow u_\infty \quad \text{ in  } C^0_{\mathrm{loc}}((0,R])\quad \text{as  } n\rightarrow\infty.
\end{equation}
To see \eqref{convergence for un in C0 local}, let us define
\begin{equation*}
z_n:=\sqrt{u_n}\,e^{-\frac{v_n}{2} }.
\end{equation*}
A direct computation gives
\begin{equation*}
z_n' = \frac12e^{-\frac{v_n}{2}} \left( \frac{u_n'}{\sqrt{u_n}}-\sqrt{u_n} v_n' \right) = \frac{1}{2}e^{-\frac{v_n}{2}}g_n,
\end{equation*}
which together with \eqref{2.7} implies
\begin{equation*} \label{3.11}
\norm{z_n'}_{L^2_r(\varepsilon,R)} \leq\frac{\varepsilon^\frac{1-N}{2}}{2} \norm{g_n}_{L_r^2(\varepsilon,R)}\rightarrow0 \quad\text{as } n\rightarrow\infty.
\end{equation*}
Moreover,
\begin{equation*}
\int_\varepsilon^R z_n^2dr=\int_\varepsilon^R u_ne^{-v_n}dr\leq \varepsilon^{1-N}\int_\varepsilon^R u_n\,r^{N-1}dr\leq \varepsilon^{1-N} M.
\end{equation*}
Thus, for each $n$, we can choose $r_n\in[\varepsilon,R]$ such that $z_n(r_n)\leq \sqrt{\frac{M\varepsilon^{1-N}}{R-\varepsilon}}$. Consequently, after passing to a subsequence, we may assume that
\begin{equation*}
z_n(r_n)\rightarrow a_\varepsilon
\end{equation*}
for some constant $a_\varepsilon\geq0$. By the fundamental theorem of calculus and the Cauchy-Schwarz inequality, for any $r\in[\varepsilon,R]$ we have
\begin{equation*}
\begin{split}
	|z_n(r)-a_\varepsilon|&\leq |z_n(r)-z_n(r_n)|+|z_n(r_n)-a_\varepsilon|\\
	&\leq \int_\varepsilon^R|z_n'(s)|ds+|z_n(r_n)-a_\varepsilon|\\
	&\leq \sqrt{R-\varepsilon}\|z_n'\|_{L^2(\varepsilon,R)}+|z_n(r_n)-a_\varepsilon|\rightarrow0 \quad\text{as } n\rightarrow\infty.
\end{split}
\end{equation*}
By a diagonal argument and the uniqueness of uniform limits on overlapping intervals, there exists a constant $a\geq0$ such that
\begin{equation*}
	z_n\rightarrow a
	\quad\text{in }C^0_{\mathrm{loc}}((0,R])\quad\text{as }n\rightarrow\infty.
\end{equation*}
Hence
\begin{equation*} \label{3.12}
u_n=z_n^2e^{v_n} \rightarrow u_\infty \quad \text{ in  } C^0_{\mathrm{loc}}((0,R])\quad \text{as  } n\rightarrow\infty,
\end{equation*}
where
\begin{equation}\label{indentity for uinfty}
u_\infty:=a^2e^{v_\infty}.
\end{equation}
This is \eqref{convergence for un in C0 local}.

From the equation
\begin{equation} \label{3.13}
v_n'' = -\frac{N-1}{r}v_n' +v_n -u_n -f_n,
\end{equation}
since $v_n$ is uniformly bounded in $H^1([\varepsilon,R])$, $u_n,v_n$ is local uniformly bounded and $f_n\rightarrow0$ in $L^2([\varepsilon,R])$ as $n\rightarrow\infty$, we claim that $v_n$ is bounded in $H^2([\varepsilon,R])$. Then the compact embedding $H^2([\varepsilon,R])\Subset C^1([\varepsilon,R])$ implies
\begin{equation}\label{3.14}
v_n\rightarrow v_\infty \qquad\text{in }C^1([\varepsilon,R])  \quad\text{as } n\rightarrow\infty.
\end{equation}
By the local $C^1$ uniform  convergence of $v_n$, the local $C^0$  uniform convergence of $u_n$, and $f_n\rightarrow0$ in $L^2([\varepsilon,R])$  as $n\rightarrow\infty$, we again deduce from \eqref{3.13} that
\begin{equation*}
\begin{split}
v_n''\rightarrow-\frac{N-1}{r}v_\infty'+v_\infty-u_\infty \quad\text{in }L^2([\varepsilon,R])  \quad\text{as } n\rightarrow\infty.
\end{split}
\end{equation*}
This implies $v_\infty \in C^2([\varepsilon,R])$ and it satisfies
\begin{equation}\label{equation for v infty}
v_\infty''= -\frac{N-1}{r}v_\infty'+v_\infty-u_\infty \quad \text{on } (0,R].
\end{equation}
Moreover, it infer from \eqref{indentity for uinfty} that $u_\infty \in C^2([\varepsilon,R])$ and
\begin{equation}\label{equation for u infty}
u'_\infty=u_{\infty}v'_\infty\quad \text{on } (0,R].
\end{equation}

We now prove \eqref{3.9}. Fixing $r\in(0,R)$, we have
\begin{equation}\label{equality for integral un rho - u}
	\begin{split}
		\int_0^R |u_n(\rho)-u_\infty(\rho)| \rho^{N-1}d\rho &= \int_0^r |u_n(\rho)-u_\infty(\rho)| \rho^{N-1}d\rho + \int_r^R|u_n(\rho)-u_\infty(\rho)|\rho^{N-1}d\rho\\
		&\le \int_0^r u_n(\rho)\rho^{N-1}d\rho +\int_0^r u_\infty(\rho)\rho^{N-1}d\rho\\
		&\quad+
		\int_r^R |u_n(\rho)-u_\infty(\rho)|
		\rho^{N-1}d\rho,
	\end{split}
\end{equation}
where the last term tends to zero since
\begin{equation*}
	\int_r^R |u_n(\rho)-u_\infty(\rho)| \rho^{N-1}d\rho  \le \frac{R^N-r^N}{N} \sup_{\rho\in[r,R]} |u_n(\rho)-u_\infty(\rho)|\rightarrow0
	\quad\text{as }n\rightarrow\infty
\end{equation*}
by \eqref{convergence for un in C0 local}. Since \eqref{3.3} implies that
\begin{equation*} \label{3.16}
		\sup_n\int_0^r u_n(\rho)\rho^{N-1}d\rho \le C_1\left( r^{\frac{N-2}{2}}+r^{\frac{N}{2}} \right)\to 0 \quad\text{as }r\to0,
\end{equation*}
where $C_1=C_1(M,K_0,R)>0$, based on Fatou's lemma we infer that
\begin{equation*}\label{3.17}
		\int_0^r u_\infty \rho^{N-1}d\rho\rightarrow 0 \quad\text{as }r\rightarrow0.
\end{equation*}
This shows that
\begin{equation}
	u_n\rightarrow u_\infty \quad\text{in }L_r^1(0,R)
\end{equation}
by leting $n\rightarrow \infty $ and then $r\rightarrow 0$ in \eqref{equality for integral un rho - u}. Hence \eqref{3.9} holds. As a consequence, we claim that $a>0$, and therefore $u_\infty(r)=a^2e^{v_\infty(r)}>0$ for $r\in(0,R]$.

We finally prove the  convergence for $v_n$ in $\Hrad$.  By \eqref{3.5} and \eqref{3.6}, there is a constant $C_2=C_2(M,K_0,R)>0$ such that
\begin{equation*}
\sup_n
\int_0^r\bigl((v_n'(\rho))^2+v^2_n(\rho)\bigr)\rho^{N-1}d\rho \le C_2\left( r^{\frac{N-2}{2}}+r^{\frac{N}{2}} +r^N+r^2+r \right)\rightarrow 0\quad\text{as } r\rightarrow0,
\end{equation*}
whereas, again by Fatou's lemma,
\begin{equation*}
\int_0^r\bigl((v_\infty')^2 +v_\infty^2\bigr)\rho^{N-1}d \rho\rightarrow 0\quad\text{as } r\rightarrow 0.
\end{equation*}
Due to the local $C^1$ uniform convergence of $v_n$ in \eqref{3.14}, one can find a constant $C_3=C_3(M,K_0,R)>0$ such that
\begin{equation*}
\begin{split}
\limsup_{n\rightarrow\infty} \norm{v_n-v_\infty}_{\Hrad}^2
&= \limsup_{n\rightarrow\infty} \bigg[\int_0^r \Bigl( |v_n'(\rho)-v_\infty'(\rho)|^2 + |v_n(\rho)-v_\infty(\rho)|^2  \Bigr)\rho^{N-1}d\rho\\
&\quad +  \int_r^R \Bigl( |v_n'(\rho) -v_\infty'(\rho)|^2 + |v_n(\rho)-v_\infty(\rho)|^2 \Bigr)\rho^{N-1}d\rho \bigg]\\
&\leq C_3\left( r^{\frac{N-2}{2}}+r^{\frac{N}{2}}+r^N+r^2+r\right),
\end{split}
\end{equation*}
which, upon letting $r\rightarrow 0$, entails
\begin{equation}\label{inequality for H1 norm for vn}
v_n\rightarrow v_\infty \quad\text{in }\Hrad \quad\text{as } n\rightarrow \infty.
\end{equation}
In particular,
\begin{equation*}
v_\infty'(R) = \lim_{n\rightarrow\infty} v_n'(R) = 0\quad\text{and}\quad   u_\infty'(R) =0.
\end{equation*}
Moreover, $v_\infty>0$ on $(0,R]$  by the maximum principle.  In fact, if $v_\infty(r_0)=0$ for some $r_0\in(0,R)$, then $r_0$ is a local minimum and hence
$v_\infty'(r_0)=0$, $v_\infty''(r_0)\ge0$. However, $v_\infty''(r_0)=-u_\infty(r_0)<0$, which is a contradiction. If $v_\infty(R)=0$, since
$v_\infty'(R)=0$, then $v_\infty''(R)=-u_\infty(R)<0$. By the continuity of $v_\infty''$ up to $R$ and Taylor's expansion at $R$, we obtain $v_\infty(r)<0$ for $r<R$
sufficiently close to $R$, again contradicting $v_\infty\geq0$. In view of \eqref{convergence for un in C0 local}, \eqref{3.14}, \eqref{equation for v infty}, \eqref{equation for u infty}, \eqref{inequality for H1 norm for vn} and the positivity of $(u_{\infty},v_{\infty})$, we complete the proof of the lemma.
\end{proof}

\section{Singularity estimates for stationary states}\label{s4}

The stationary limit obtained in Lemma \ref{l3.3} may be singular at the origin. Therefore, we consider near-origin estimates for arbitrary positive stationary solutions with finite mass. These estimates will justify the boundary limits needed in the subsequent energy analysis. Specifically, we have the following claim.

\begin{lemma}\label{l4.1}
Let $N\geq 3$, and let $(u_s,v_s)\in \mathcal{S}_{M,N}$ be a radial stationary solution.  Then  for any $\theta\in(0,1)$, there exists $r_\theta>0$ such that the following hold:
\begin{enumerate}[(1)]
	\item If $v_s$ is bounded on $(0,r_\theta)$, then $r^2u_s(r)\rightarrow0$ as $r\rightarrow0$;
	\item If $v_s$ is unbounded on $(0,r_\theta)$, then there exists a constant $C=C(N)>0$ such that
	\begin{equation}
		\label{4.1}
			u_s(r)\le\frac{2N}{\theta} r^{-2},\quad v_s(r)\le C(1+|\log r|)\quad\text{and}\quad | v_s'(r)|\le Cr^{-1},\quad r\in(0,r_{\theta}).
	\end{equation}
\end{enumerate}
	In addition,  the following integrability properties are satisfied:
\begin{equation} \label{4.2}
	v_s\in\Hrad, \quad u_s\log u_s\in L_r^1(0,R)\quad\text{and}\quad u_sv_s\in L_r^1(0,R).
\end{equation}
\end{lemma}
\begin{remark}
	Lemma \ref{l4.1} shows that the growth restriction (\ref{1.5}) near the origin is automatically satisfied. Thus,  in contrast to \cite{M2020}, no extra growth condition needs to be imposed in the definition of $\mathcal{S}_{M,N}$.
\end{remark}
\begin{proof}
Since $u_s>0$ and $u_s'=u_sv_s'$, one can find a constant $a>0$ such that
\begin{equation}\label{4.3}
u_s=a e^{v_s}.
\end{equation}
Due to the inequality $v_s\le e^{v_s}$ for $v_s\ge0$, the mass constraint $\|u_s\|_{L_r^1(0,R)}=M$  implies
\begin{equation}\label{4.4}
\int_0^R v_s\,r^{N-1}dr \le \frac{1}{a}\int_0^R u_s r^{N-1}dr =\frac{M}{a}.
\end{equation}

Set
\begin{equation*}
q(r):=r^{N-1}v_s'(r) \quad\text{for } r\in(0,R].
\end{equation*}
Then
\begin{equation}\label{4.5}
q'(r)=r^{N-1}\bigl(v_s(r)-u_s(r)\bigr) \quad\text{for } r\in(0,R].
\end{equation}
By \eqref{4.4},  we have $q'\in L^1(0,R)$.  For any $0<r_1<r_2\leq R$, the fundamental theorem of calculus yields
\begin{equation*}
|q(r_2)-q(r_1)| \leq \int_{r_1}^{r_2}|q'(r)|dr.
\end{equation*}
Absolute continuity of the integral implies that there exists a finite constant $\ell\in\mathbb R$ such that
\begin{equation*}
\ell:=\lim_{r\rightarrow0} q(r).
\end{equation*}
We next claim that $\ell=0$. Indeed, if $\ell>0$,  there exists $r_0>0$ such that $v_s'(r)\geq \ell r^{1-N}/2$ for $r\in(0,r_0)$, which implies that
\begin{equation*}
v_s(r_0)-v_s(r) \ge \frac{\ell}{2(N-2)} \bigl(r^{2-N}-r_0^{2-N}\bigr)\rightarrow+\infty \quad\text{as } r\rightarrow0,
\end{equation*}
contradicting the positivity of $v_s$. On the other hand, if $\ell<0$, for sufficiently small $r_0$, we have $v_s'(r)\leq \ell r^{1-N}/2<0$ for $r\in(0,r_0)$, and hence
\begin{equation*}
v_s(r) \geq v_s(r_0) - \frac{\ell}{2(N-2)} \bigl(r^{2-N}-r_0^{2-N}\bigr)\geq  - \frac{\ell}{2(N-2)} \bigl(r^{2-N}-r_0^{2-N}\bigr).
\end{equation*}
Taking $r_0<1$ sufficiently near zero, one has $v_s(r)\geq N|\log r|$ for $r\in(0,r_0)$, which along with (\ref{4.3}) gives
\begin{equation*}
u_s(r)\ge  a e^{-N\log r} \ge a r^{-N}\rightarrow\infty \quad\text{as } r\rightarrow0,
\end{equation*}
which contradicts the mass constraint $\|u_s\|_{ L_r^1 (0,R)}=M$. Hence $\ell=0$, and integration yields
\begin{equation}\label{4.6}
\lim_{\varepsilon\rightarrow0} \int_\varepsilon^r - q'(\rho)d\rho  =  -r^{N-1}v_s'(r)= \int_0^r \bigl(u_s(\rho)-v_s(\rho)\bigr)\rho^{N-1}d\rho.
\end{equation}

If $v_s$ is bounded near the origin, then $u_s=ae^{v_s}$ is also bounded. Hence,
$$
r^2u_s(r)\to0\quad\text{as }r\rightarrow 0.
$$
Moreover, by \eqref{4.6}, one can find a positive constant $C_1=C_1(N)$ such that
$$
|v_s'(r)|\leq \sup\limits_{0<\rho<r_{\theta}}(u_s(\rho)+v_s(\rho)) \frac{r}{N} \le C_1 r
$$
near the origin. Consequently, all the integrability properties in \eqref{4.2} follow immediately.

On the other hand, if $v_s$ is unbounded near zero,  define
\begin{equation*}
P(s):=ae^s-\frac{s^2}{2}, \qquad H(r):=\frac12v_s'(r)^2+P(v_s(r)).
\end{equation*}
Since $P'(v_s)=u_s-v_s$, applying $\eqref{1.4}_2$ yields
\begin{equation}\label{4.8}
H'(r)= v_s'v_s''+(u_s-v_s)v_s'= -\frac{N-1}{r}v_s'(r)^2 \leq0.
\end{equation}
We next prove
\begin{equation}\label{4.9}
v_s(r)\rightarrow +\infty \quad\text{as } r\rightarrow0.
\end{equation}
Suppose that there exist a constant $K>0$ and a sequence of points tending to zero at which $v_s\le K$. Using the unboundedness of $v_s$, choose $
s_0>r_1>s_1>r_2>s_2>\cdots>0$ such that
\begin{equation*}
v_s(s_j)>K+1 \quad(j\ge0), \quad v_s(r_j)\le K \quad(j\ge1).
\end{equation*}
Let $\xi_j\in[s_j,s_{j-1}]$ be a point at which $v_s$ achieves its minimum. Then
\begin{equation*}
v_s(\xi_j)\le K, \quad v_s'(\xi_j)=0, \quad\xi_j\rightarrow0.
\end{equation*}
For fixed $r>0$ and $j$ sufficiently large that $\xi_j<r$, the monotonicity
in \eqref{4.8} yields
\begin{equation*}
P(v_s(r)) \le H(r) \le H(\xi_j) = P(v_s(\xi_j)) \le \max_{0\le s\le K}P(s).
\end{equation*}
Since $P(s)\to +\infty$ as $s\to +\infty$, this contradicts the unboundedness assumption on $v_s$.  Thus \eqref{4.9} holds. From \eqref{4.3} and \eqref{4.9}, we have
\begin{equation*}
\frac{v_s(r)}{u_s(r)}
= \frac{v_s(r)}{ae^{v_s(r)}}\rightarrow 0 \quad\text{as }r\rightarrow0.
\end{equation*}
For fixed $\theta\in(0,1)$, there exists $r_\theta>0$ such that
\begin{equation*}
v_s(r)\le(1-\theta)u_s(r)  \quad\text{for } r\in(0,r_\theta).
\end{equation*}
Together with \eqref{4.6}, this gives
\begin{equation*}
-r^{N-1}v_s'(r) = \int_0^r \bigl(u_s(\rho)-v_s(\rho)\bigr)\rho^{N-1}d\rho \ge  \theta\int_0^r u_s(\rho)\rho^{N-1}d\rho>0.
\end{equation*}
Thus $v_s'(r)<0$ and $u_s'(r)=u_s(r)v_s'(r)<0$ on $(0,r_\theta)$.  Consequently, we obtain
\begin{equation}\label{4.10}
\bigl(e^{-v_s(r)}\bigr)'=-v_s'(r)e^{-v_s(r)} \ge \theta r^{1-N}e^{-v_s(r)} \int_0^r u_s(\rho)\rho^{N-1}d\rho \ge \frac{\theta r}{N}u_s(r)e^{-v_s(r)}= \frac{\theta a}{N}r.
\end{equation}
By \eqref{4.9}, $e^{-v_s(r)}\rightarrow0$ as $ r\rightarrow 0$, which allows us  to integrate \eqref{4.10} from $0$ to $r$ and yields
\begin{equation*}
e^{-v_s(r)} \ge \frac{\theta a}{2N}r^2,
\end{equation*}
which is the first estimate in \eqref{4.1}.  Since $\theta\in(0,1)$ is arbitrary, we further obtain
\begin{equation*}
\limsup_{r\rightarrow0}r^2u_s(r)\le 2N.
\end{equation*}

We next discuss the energy regularity in the unbounded case of $v_s$. Choosing  $\theta=\frac{1}{2}$  gives rise to
\begin{equation*}
u_s(r)\le 4Nr^{-2}   \quad\text{for } r\in(0,r_\theta),
\end{equation*}
which together with \eqref{4.3} yields
\begin{equation*}
v_s(r)=\log\frac{u_s(r)}{a}\le \log\frac{4N}{a} +2|\log r|  \quad\text{for } r\in(0,r_\theta).
\end{equation*}
Using \eqref{4.6}, we obtain
\begin{equation*}
\begin{split}
|v_s'(r)| &\le r^{1-N} \int_0^r\bigl(u_s(\rho)+v_s(\rho)\bigr)\rho^{N-1}d\rho\\
&\le 4N r^{1-N}\int_0^r\rho^{N-3}d\rho + r^{1-N}\int_0^r\left(\log\frac{4N}{a}+2|\log\rho|\right)\rho^{N-1}d\rho\\
&\le C_2 r^{-1}  \quad\text{for } r\in(0,r_\theta),
\end{split}
\end{equation*}
where $C_2=C_2(N)>0$.
This proves \eqref{4.1}.  Since $N\ge3$,  we conclude that
\begin{equation*}
\begin{split}
\int_0^{R} \left( v^2_s(\rho) +(v_s'(\rho))^2 \right) \rho^{N-1}d\rho
&=  \int_0^{r_\theta} \left( v^2_s(\rho) +(v_s'(\rho))^2 \right) \rho^{N-1}d\rho  + \int_{r_\theta}^{R} \left( v^2_s(\rho)+(v_s'(\rho))^2 \right) \rho^{N-1}d\rho \\
& \leq C_3  \left(\int_0^{r_\theta} \rho^{N-3}d\rho +1\right) <\infty,
\end{split}
\end{equation*}
 where $C_3=C_3(N)>0$, that is, $v_s\in\Hrad$.  Moreover, due to
\begin{equation*}
\begin{split}
|u_s\log u_s| +u_sv_s &=    | u_s\log a +u_sv_s| +u_sv_s \\
&\le |u_s\log a|+2u_sv_s\\
&\le C_4  r^{-2}(1+|\log r|)  \quad\text{for } r\in(0,r_\theta),
\end{split}
\end{equation*}
this is integrable against $r^{N-1}dr$ that
\begin{equation*}
\begin{split}
\int_0^{R}\left( |u_s \log u_s| + u_sv_s \right) r^{N-1}dr &\leq C_4\int_0^{r_\theta}\left(1+|\log r|\right)r^{N-3}dr+\int_{r_\theta}^{R}\left(|u_s\log u_s|+u_sv_s \right) r^{N-1}dr\\
&=C_4\int_0^{r_\theta} r^{N-3}\left(1+|\log r|\right)dr+C_5<\infty,
\end{split}
\end{equation*}
 with two positive constants $C_4=C_4(N)$ and $C_5=C_5(N)$,  which proves \eqref{4.2}. Thus, we complete the proof.
\end{proof}
From  Lemma \ref{l4.1}, we see that $\mathcal{E}[u_s,v_s]$ is well-defined for all positive radial stationary solutions $(u_s,v_s)$ with mass $M$. Moreover, arguing as in the proof of this lemma, we have
\begin{equation}\label{4.11}
	r^N u_s(r)\rightarrow0,\quad r^N v^2_s(r)\rightarrow0,\quad r^N(v_s'(r))^2\rightarrow0\quad\text{and}\quad r^{N-1}v_s(r)v'_s(r)\rightarrow0 \quad\text{as } r\rightarrow0.
\end{equation}
Based on these estimates near the origin, we next prove that $\mathcal{E}[u_s,v_s]$ possesses a uniform lower bound, and hence $\widetilde{\mathcal E}_{*,N}(M)>-\infty$.
\begin{lemma}\label{l5.1}
	Let $N\geq 3$, $M>0$, and let $\Omega=B_R(0)$. Then any radial stationary solution $(u_s,v_s)\in \mathcal{S}_{M,N}$ satisfies
	\begin{equation}\label{5.1}
		\E[u_s,v_s]\geq M\log\frac{MN}{R^N}-\frac{1}{N-2}\left(NM+\frac{M^2 R^N}{2}\left[\frac{N}{R^N(1-2^{-N})}+\frac{2^{N-2}-1}{(N-2)R^{N-2}}\right]^2\right).
	\end{equation}
	Moreover,  there holds that
	\begin{equation*}
		-\infty<\widetilde{\mathcal E}_{*,N}(M)<\infty.
	\end{equation*}
\end{lemma}

\begin{proof}
	We first observe that the set $\mathcal{S}_{M,N}$ is nonempty, since the constant pair $u_s=v_s=MN/R^N$ is a radial stationary solution belonging to $\mathcal{S}_{M,N}$.  Hence $\widetilde{\mathcal E}_{*,N}(M)<\infty$.
	
	Now integrating the second equation of \eqref{1.4} over $[\varepsilon,R]$  gives
	\begin{equation}
		\left[r^{N-1}v_s'(r)\right]_\varepsilon^R=\int_\varepsilon^R(v_s-u_s)r^{N-1}dr,
	\end{equation}
where using $v_s'(R)=0$, \eqref{4.11} and the mass constraint $\|u_s\|_{L_r^1 (0,R)}=M$, we obtain
	\begin{equation*}\label{5.3}
		\int_0^Rv_s\,r^{N-1}dr= \int_0^R u_s r^{N-1}dr= M.
	\end{equation*}
Furthermore, we have
\begin{equation*}
	r^{N-1}v_s'(r) = \int_0^r (v_s - u_s)\rho^{N-1}d\rho \quad\text{and}\quad |v_s'(r)| \leq M r^{1-N}\quad\text{for}\,\,r\in(0,R).
\end{equation*}

Testing the second equation of \eqref{1.4} both sides against $r^{N}v_s'$, and using $u_s'=u_sv_s'$ and $v_s'(R)=0$, we repeat the same calculation in Lemma \ref{lemma for equalitity for rNu} and integrate over $[\varepsilon,R]$ to find that
	\begin{equation*}
		\begin{split}
			&\frac{N-2}{2}\int_\varepsilon^R(v_s')^2r^{N-1}dr
			+\frac N2\int_\varepsilon^Rv_s^2r^{N-1}dr\\
			&=N\int_\varepsilon^R u_sr^{N-1}dr-R^Nu_s(R)
			+\varepsilon^Nu_s(\varepsilon)+\frac{R^N}{2}v_s(R)^2
			+\frac{\varepsilon^N}{2}\bigl(v_s'(\varepsilon)^2-v_s(\varepsilon)^2\bigr).
		\end{split}
	\end{equation*}
Based on \eqref{4.11} again, letting $\varepsilon\rightarrow0$ yields
	\begin{equation}\label{5.4}
		\begin{split}
			\frac{N-2}{2} \int_0^R(v_s')^2 r^{N-1}dr +\frac{N}{2} \int_0^R v_s^2 r^{N-1}dr &=NM-R^Nu_s(R)+\frac{R^N}{2}v^2_s(R)\\
			& \le NM +\frac{R^N}{2}v^2_s(R).
		\end{split}
	\end{equation}
Since $\int_0^R v_s r^{N-1}dr=M$, there exists $r_0 \in [R/2, R]$ such that $v_s(r_0)\leq MN/[R^N(1-2^{-N})]$. Therefore,
	\begin{equation*}
		\begin{split}
			v_s(R) &\leq v_s(r_0) + \int_{r_0}^R |v_s'(r)|dr \\
			&\leq \frac{MN}{R^N(1 - 2^{-N})} + \frac{M(2^{N-2} - 1)}{(N - 2)R^{N-2}}.
		\end{split}
	\end{equation*}
Substituting this into \eqref{5.4} yields
	\begin{equation}\label{5.5}
			\|v_s\|_{H_r^1(0,R)}^2 \leq \frac{2}{N - 2} \left( NM + \frac{M^2 R^N}{2} \left[ \frac{N}{R^N(1 - 2^{-N})} + \frac{2^{N-2} - 1}{(N - 2)R^{N-2}} \right]^2 \right).
	\end{equation}

Multiplying the second equation of \eqref{1.4} by $v_s$ and integrating by parts on $[\varepsilon,R]$, then using \eqref{4.11} and letting $\varepsilon\rightarrow0$, we obtain
		\begin{equation*}
		\begin{split}
			\int_0^Ru_sv_s\,r^{N-1}dr = \norm{v_s}_{\Hrad}^2.
		\end{split}
	\end{equation*}
Substituting it into $\E[u_s,v_s]$ yields
		\begin{equation*}\label{5.6}
			\E[u_s,v_s]=\int_0^Ru_s\log u_s\,r^{N-1}dr - \frac12\norm{v_s}_{\Hrad}^2,
	\end{equation*}
where invoking the fact that $\int_0^Ru_s\log u_sr^{N-1}dr\geq M\log (MN/R^N)$ by Jensen's inequality and \eqref{5.5}, we obtain \eqref{5.1}.
\end{proof}

\begin{proof}[{\rm\textbf{Proof of Theorem \ref{t1.1}}}]
	Suppose for contradiction that $ T_{\max}=\infty$. According to Lemmas \ref{l2.2} and \ref{l3.3}, it is possible to pick a subsequence $\{t_n\}_{n\in\mathbb{N}}$ of time sequence and positive classical function $(u_\infty,v_\infty)\in\mathcal{S}_{M,N}$ solving \eqref{1.4} and satisfying \eqref{4.11} on $(0,R]$. Moreover, we adopt the same notations in \eqref{definition of un vn and fn} and find that
	\begin{equation*}
		\norm{f_n}_{L_r^2(0,R)}+\norm{g_n}_{L_r^2(0,R)}\rightarrow 0,
	\end{equation*}
and
		\begin{equation*}
		u_n(r)\rightarrow u_\infty(r)\qquad\text{for every }r\in(0,R],
	\end{equation*}
as well as
	\begin{equation*}\label{5.10}
			\norm{v_n}_{\Hrad}^2\rightarrow\norm{v_\infty}_{\Hrad}^2,
	\end{equation*}
as $n\rightarrow\infty$. As a consequence,
\begin{equation*}\label{5.11}
	\begin{split}
		\int_0^Ru_\infty\log u_\infty r^{N-1}dr \le \liminf_{n\rightarrow\infty} \int_0^Ru_n\log u_nr^{N-1}dr
	\end{split}
\end{equation*}
by  Fatou's lemma, and
\begin{equation*}
		\left| \int_0^Rf_nv_n\,r^{N-1}dr\right|\le  \norm{f_n}_{L_r^2(0,R)} \norm{v_n}_{L_r^2(0,R)}\rightarrow0 \quad\text{as } n\rightarrow\infty
\end{equation*}
by H\"{o}lder's inequality.

Observing that
\begin{equation*}\label{5.9}
		\E[u_n,v_n] = \int_0^Ru_n\log u_n\,r^{N-1}dr - \frac12\norm{v_n}_{\Hrad}^2 + \int_0^Rf_nv_n\,r^{N-1}dr,
\end{equation*}
we derive the following lower semicontinuity
\begin{equation*}\label{5.8}
		\E[u_\infty,v_\infty]\le\liminf_{n\rightarrow\infty}\E[u_n,v_n].
\end{equation*}
However, the non-increasing property of $\mathcal{E}$ gives
\begin{equation*}
		\widetilde{\mathcal E}_{*,N}(M) \le \E[u_\infty,v_\infty] \le \liminf_{n\rightarrow\infty} \E[u(t_n),v(t_n)]\le \E[u_0,v_0],
	\end{equation*}
which  contradicts  \eqref{1.7}.  Hence $T_{\max}<\infty$, and we have proved finite-time blow-up.
\end{proof}

\section{Appendix}\label{appendix}
In this section, we construct smooth positive radial initial data with given mass $M>0$ and arbitrarily low energy. This together with Lemma \ref{l5.1} shows that the strict energy condition in Theorem \ref{t1.1} is non-vacuous.
\begin{proposition}\label{p5.3}
For any $N\geq 3$ and $M>0$, there exist smooth positive radial pairs $(u_\varepsilon,v_\varepsilon)\in \mathcal{ID}$  such that 
\begin{equation*}
\begin{split}
\int_0^R u_\varepsilon\,r^{N-1}dr=M
\end{split}
\end{equation*}
and
\begin{equation}\label{5.12}
\begin{split}
\E[u_\varepsilon,v_\varepsilon]\rightarrow -\infty \quad\text{as }\varepsilon\rightarrow0.
\end{split}
\end{equation}

\end{proposition}

\begin{proof}
Let $0\not\equiv\phi\in C_0^\infty(B_1(0))$ be nonnegative and radial, and set
\begin{equation*}
\begin{split}
\psi(s):=
\frac{\phi(s)}
{\int_0^1\phi(\rho)\rho^{N-1}d\rho}.
\end{split}
\end{equation*}
A simple calculation yields
\begin{equation*}
\begin{split}
&\int_0^1\psi(s)s^{N-1}ds=1,\quad A:=\int_0^1(\phi'(s))^2s^{N-1}ds>0  \quad\text{and}\quad  B:=\int_0^1\psi(s)\phi(s)s^{N-1}ds>0.
\end{split}
\end{equation*}
For $0<\varepsilon<\min\{1,R\}$ and $m\in(0,M)$, we define
\begin{equation*}
\begin{split}
u_\varepsilon(r):=\tilde a+ m\varepsilon^{-N}\psi\left(\frac r\varepsilon\right)
\quad\text{and}\quad
v_\varepsilon(r):=1+ \tilde b\varepsilon^{2-N}\phi\left(\frac r\varepsilon\right),
\end{split}
\end{equation*}
where
\begin{equation*}
\begin{split}
\tilde{a}:=\frac{M-m}{V_N}>0 \quad\text{and}\quad \tilde{b}:=\frac{m B}{A }>0
\end{split}
\end{equation*}
with  $V_N:=\int_0^R r^{N-1}dr=\frac{R^N}{N}$. Since $\phi,\psi\in C_0^\infty(B_1(0))$ are nonnegative and radial, $(u_\varepsilon,v_\varepsilon)$ is a smooth positive radial pair satisfying $\partial_\nu u_\varepsilon=\partial_\nu v_\varepsilon=0$ on $\partial B_R(0)$ and
\begin{equation*}
\begin{split}
\int_0^R u_\varepsilon(r)r^{N-1}dr
&=\tilde a V_N+m\varepsilon^{-N}\int_0^\varepsilon
\psi\left(\frac r\varepsilon\right)r^{N-1}dr\\
&=\tilde a V_N+m\int_0^1\psi(s)s^{N-1}ds\\
&=M.
\end{split}
\end{equation*}
Hence $(u_\varepsilon,v_\varepsilon)\in\mathcal{ID}$. Let $s=\frac{r}{\varepsilon}$,   a direct computation yields
\begin{equation}\label{5.13}
\begin{split}
\frac{1}{2} \int_0^R(v_\varepsilon')^2 r^{N-1}dr = \frac{\tilde{b}^2A}{2}\varepsilon^{2-N},
\end{split}
\end{equation}
as well as
\begin{equation}
\begin{split}
\int_0^Ru_\varepsilon v_\varepsilon\,r^{N-1}d r &= \int_0^Ru_\varepsilon\,r^{N-1}d r +
\tilde{b}\varepsilon^{2-N} \int_0^Ru_\varepsilon(r)\phi\left(\frac{r}{\varepsilon}\right) r^{N-1}dr\\
&= M + \tilde{b}mB\varepsilon^{2-N}  + \tilde{a} \tilde{b}\varepsilon^2 \int_0^1\phi(s)s^{N-1}ds
\end{split}
\end{equation}
and
\begin{equation}
\begin{split}
\frac12\int_0^R v_\varepsilon^2r^{N-1}dr
={}&\frac{V_N}{2}
+\tilde b\varepsilon^2
\int_0^1\phi(s)s^{N-1}ds\\
&+\frac{\tilde b^2}{2}\varepsilon^{4-N}
\int_0^1\phi(s)^2s^{N-1}ds.
\end{split}
\end{equation}
Moreover, we derive from the fact  $ 0<\tilde a\le u_\varepsilon(r)\le(\tilde a+m\|\psi\|_{L^\infty})\varepsilon^{-N}$ that
\begin{equation}\label{5.14}
\begin{split}
\left|\int_0^R u_\varepsilon\log u_\varepsilon
\,r^{N-1}dr\right|
\le M\left(
|\log\tilde a|
+\log\left(1+\frac{m\|\psi\|_{L^\infty}}{\tilde a}\right)
+N|\log\varepsilon|\right).
\end{split}
\end{equation}
Collecting \eqref{5.13}-\eqref{5.14} gives rise to
\begin{equation*}
\begin{split}
\E[u_\varepsilon,v_\varepsilon]&=\left(\frac{\tilde b^2A}{2} -\tilde b mB\right)\varepsilon^{2-N} +O\left(1+|\log\varepsilon|+\varepsilon^{4-N}\right)\\
&=-\frac{m^2B^2}{2A}\varepsilon^{2-N} +O\left(1+|\log\varepsilon|+\varepsilon^{4-N}\right)\rightarrow -\infty \quad\text{as }\varepsilon\rightarrow0,
\end{split}
\end{equation*}
because $N>2$. This completes the proof.
\end{proof}


%


\end{document}